\documentclass[11pt,a4paper]{amsart}
\usepackage[utf8]{inputenc}
\usepackage[T1]{fontenc}
\usepackage{lmodern}
\usepackage[english]{babel}
\usepackage[margin=2.8cm]{geometry}
\usepackage{microtype}
\usepackage[hidelinks]{hyperref}
\usepackage{url}

\title{The risk of an AI religion in mathematics}
\author{Carlo Gasbarri}
\address{Carlo Gasbarri, IRMA, UMR 7501, 7 rue Ren\'e-Descartes, 67084 Strasbourg Cedex}
\email{gasbarri@math.unistra.fr}
\date{9 December 2026}

\begin{document}
\begin{abstract}
Some considerations on knowledge and the acquisition of knowledge in the Middle Ages and from the Renaissance onwards, and on how this relates to the use of AI in mathematics.
\end{abstract}
\maketitle

For roughly a thousand years, Europe had a simple and efficient system for acquiring knowledge. A small number of exceptionally qualified individuals, saints, prophets, and hermits who had spent enough decades in the desert or on top of a pillar, were granted direct access to the transcendent. The word comes from the Latin \emph{transcendere}, from \emph{trans}, ``beyond'', and \emph{scandere}, ``to climb'': the transcendent is what lies over the wall, outside the human world altogether. These privileged few received messages from that outside, wrote them down or had them written down, and then, very sensibly, died.

Everyone else got the follow-up work. Monks, philosophers and scholars spent the next several centuries copying the messages, glossing them, reconciling the passages that seemed to contradict each other, and writing commentaries on the commentaries. Whether the messages were true was not on the agenda; that had been settled at the source. What they meant was the open question, and it was open enough to keep the best minds of a continent busy for generations.

The system also had a firm policy on those who tried to acquire knowledge, or freedom, by other routes. They were tried, tortured and frequently burned. The witch hunts are the darkest example. Armed with manuals such as the \emph{Malleus Maleficarum} (1487), and with a papal ruling that witchcraft was a \emph{crimen exceptum} to which the usual limits on torture did not apply, courts across Europe executed somewhere between 40,000 and 60,000 people, most of them women, often poor, old or simply inconvenient to their neighbours. The logic was impeccable: if all true knowledge came from the sanctioned source, then knowledge from anywhere else could only come from the other one.

Those who did not fit the design of the revealed texts could find their very humanity open to debate. In 1550 and 1551, at the Colegio de San Gregorio in Valladolid, Charles V halted the conquest of the Americas while a panel of theologians and jurists heard a formal dispute about the peoples living there. Juan Ginés de Sepúlveda, citing Aristotle, argued that they were natural slaves, incapable of governing themselves, whom Christians were entitled to rule and to make war on. Bartolomé de las Casas replied that they were rational, free and fully capable of receiving the faith without coercion. The judges never reached a verdict, and the conquest resumed. That the question could be asked at all, by learned men in good faith, tells us where the centre of value lay: not in the human beings in front of them, but in a scheme handed down from beyond.

Minus the stake and the inquisitors, the system turns out to be a surprisingly accurate description of how mathematics has started to work in the last few weeks. On 20 November, Levent Alpöge, cast by events in the role of the inspired hermit, announced that he and an AI had proved the Riemann Hypothesis, together with a method for its generalised version, and offered as evidence not a paper but some 17 million lines of Lean code. On 6 December, on a page hosted at the Institute for Advanced Study, Bhargav Bhatt and János Kollár, two of the most respected names in algebraic geometry, posted Lean code for resolution of singularities in positive and mixed characteristic, a problem open since Hironaka settled the characteristic-zero case in 1964. The code came from ``a person who wishes to remain anonymous (at least for now)''. The two guarantors state that they ``do not claim to have made any mathematical contributions'', that they do not guarantee the accompanying PDFs, which were written by a language model reading the code, and that so far they have ``only had a quick look'' at them. Two days later Alpöge was back, announcing with an unnamed colleague, ``heavily heavily using Claude'', the abc conjecture over number fields, effective Mordell, effective Roth and Vojta's conjecture. This time there is no PDF at all: only a terse list of statements, none obviously false or contradictory, spread over 41 Lean files in which every proof is, for now, replaced by the placeholder \texttt{sorry}.

Where the proofs do exist, checking them is no longer something a reader does with pen and paper; Bhatt and Kollár's code took several days to compile on their machine. The ordinary mathematician cannot climb to the truth unaided. They reach it through the intercession of those who have the reputation, and the computing power, to vouch for it, much as the faithful once reached God only through the Church.

To see why this matters, recall how Europe left the monastery. Between the fifteenth and the eighteenth centuries, Humanism, the Renaissance and then the Enlightenment carried out one of the deepest transformations in the history of thought. They did not abolish God, and many of their protagonists were devout. What they changed was the centre of gravity of knowledge. Truth stopped being something that descended from beyond and became something that human beings could reach, test and build for themselves.

The change ran through every field at once. The Humanists went back to ancient texts not to venerate them but to read them critically, and in 1440 Lorenzo Valla used philology to expose the Donation of Constantine as a forgery. Artists placed the human body, measured and proportioned, at the centre of the picture. Copernicus moved the Earth out of the middle of the cosmos, and paradoxically put the human mind in the middle of science: what counted was no longer what Aristotle had written, but what observation and calculation showed. Galileo turned to the book of nature, written in the language of mathematics and open to anyone who learned to read it. The Royal Society chose as its motto \emph{Nullius in verba}: take nobody's word for it.

Morality, justice and ethics followed, more slowly. Little by little the measure of what was right shifted from conformity to a revealed order towards the dignity and the suffering of actual human beings. In 1764 Cesare Beccaria's \emph{On Crimes and Punishments} attacked torture and the death penalty on the grounds of reason and humanity, not scripture. Over the following centuries the same movement produced religious toleration, the abolition of slavery, and eventually the idea, written into the Universal Declaration of Human Rights in 1948, that every person has rights simply by being human. Whether some peoples were slaves by nature became a question that could no longer even be asked.

At the heart of this revolution lies a change in the very meaning of knowing. In the old world, to know was to \emph{interpret}: to stand before a text whose truth was already guaranteed and work out what it meant. In the new world, to know is to \emph{understand}: to see for oneself why something is so. Kant gave this its motto in 1784, \emph{Sapere aude}, ``dare to know'', which he glossed as having the courage to use one's own understanding without the guidance of another. Mathematical proof was the purest expression of the new ideal. A proof does not ask to be believed. It asks to be followed, and anyone who follows it sees the truth with their own eyes.

I hope this short history of knowledge, admittedly told from a Western point of view, has been clear enough to show the paradox of the present moment. Other civilisations had their own saints and their own commentators, and their own long negotiations between revelation and reason; the story could be told differently from Baghdad, Benares or Beijing. But the shape I want to point to is the same everywhere: a movement from truth received to truth understood. And it is precisely this movement that mathematics now seems to be running in reverse.

The paradox is sharpest because of who is doing it. Mathematics was not one beneficiary among others of the Humanist turn; it was its emblem. If any human activity proved that a mind, unaided by authority, could reach certainty by itself, it was the proof. Yet mathematics is the first discipline in which knowledge is again arriving from outside: from a model whose reasoning no one can follow, in a text too long for any human to read, vouched for by a kernel and a handful of specialists. The guarantors on the Institute for Advanced Study page are, in effect, the bishops of the new order. They have not seen the revelation themselves; they only attest that it came through the proper channels.

What replaces human knowledge in this arrangement is not ignorance. It is something more like a theology of machines. The old theologians did not doubt that God knew; their task was to work out, slowly and partially, what God had said. The new mathematicians do not doubt that the machine has proved; their task is to work out, slowly and partially, what it has proved and why. Their community is already reorganising itself around this work: teams dividing files, shorter versions offered as commentaries, quarrels over whether a formal statement really says what the famous conjecture says. The Clay Mathematics Institute's statement, which welcomes the proof as historic and then looks forward to ``the struggle to establish a rigorous human understanding'' of it, reads like a council that has accepted a new scripture and appointed a commission to discover what it means.

None of this is meant as a case against using artificial intelligence, or machines of any kind, in mathematical research. I believe they are a powerful and useful tool, one that will allow us to advance enormously. They may even be revealing something uncomfortable about ourselves. Over the past century mathematics has fragmented into ever narrower specialities, each with its own language, and researchers who master one rarely have the time to learn another. That excessive specialisation has slowed, and perhaps at times blocked, the progress of knowledge. The machines seem able to do what few of us can: bring together theories and techniques that appear distant from one another, and combine them into surprising results. In this sense they are not only proving theorems; they are showing us how much connective work we had left undone.

What I want to do here is make an appeal to the mathematical community: keep the human being at the centre of knowledge. Every piece of research, however it was produced, should have as its end the growth and improvement of human understanding. A theorem that no one understands has been certified, but it has not yet been known in the full sense of the word. The machine can propose; it is up to us to understand, and to make that understanding something that can be taught, shared and built upon.

I should add that many mathematicians already work in exactly this spirit. Within days of the Riemann announcement, Luke Sernau had produced a version of the formal proof roughly two hundred times shorter, and experts were scrutinising the formal statements in public discussion. After Alpöge's claim on Hopf's problem in August, Philip Engel published notes on the proof, and others began independent formalisations. This is the Humanist attitude at work: reading the machine's text not as revelation, but as material to be questioned, reworked and made our own.

My appeal, then, is simply that this attitude never be taken for granted. It must be kept alive, defended and given the central importance it deserves, in how we fund research, how we reward it, how we train students and how we decide what counts as a result. The Renaissance began when readers stopped kneeling before texts and started asking how they were made and whether they were true. If we keep doing that with the texts the machines now give us, the age of AI need not be a new Middle Ages. It could instead be the beginning of a new Renaissance.

\section*{Sources}
\begin{small}
\begin{itemize}
\item Levent Alpöge, announcement of a proof of the Riemann Hypothesis, with Lean code, 20 November 2026. \url{https://alpo.ge/remark.pdf}
\item Levent Alpöge, announcement of results on abc, effective Mordell, effective Roth and Vojta, 8 December 2026. \url{https://x.com/__alpoge__/status/2130080183470411888}; Lean statements: \url{http://alpo.ge/statements_only.tar.gz}
\item Bhargav Bhatt and János Kollár, ``Resolutions'', Institute for Advanced Study, 6 December 2026. \url{https://www.math.ias.edu/~bhatt/resolutions/index.html}
\item Clay Mathematics Institute, ``Millennium Prize Problems Update'', 4 December 2026. \url{https://www.claymath.org/news/millennium-prize-problems-update/}
\item Heinrich Kramer, \emph{Malleus Maleficarum}, Speyer, 1487.
\item Bartolomé de las Casas, \emph{Apologia} (1550--1551); Juan Ginés de Sepúlveda, \emph{Democrates alter} (c.~1544); see Lewis Hanke, \emph{All Mankind Is One: A Study of the Disputation Between Bartolomé de Las Casas and Juan Ginés de Sepúlveda in 1550}, Northern Illinois University Press, 1974.
\item Cesare Beccaria, \emph{Dei delitti e delle pene}, Livorno, 1764.
\item Immanuel Kant, ``Beantwortung der Frage: Was ist Aufklärung?'', \emph{Berlinische Monatsschrift}, December 1784, pp.~481--494.
\end{itemize}
\end{small}

\end{document}